\documentclass[12pt]{amsart}
\usepackage{graphicx,xcolor}
\usepackage[letterpaper, left=1.1in, right=1.1in, bottom=1in, top=1in]{geometry}
\usepackage{setspace, comment}
\usepackage[colorlinks]{hyperref}
\usepackage{mathtools}
\usepackage{caption}
\usepackage{yhmath,wasysym,skak}
\usepackage{amsmath, amsthm,amssymb,enumitem}
\usepackage{ytableau}
\usepackage{permute}
\usepackage{outlines}
\usepackage{cleveref}
\usepackage{hyperref}
\usepackage{gastex}
\usepackage{tikz,marvosym}
\usepackage{pgfplots, txfonts}
\usepackage[marvosym]{tikzsymbols}
\usetikzlibrary{matrix,arrows.meta,shapes.geometric}
\usetikzlibrary{patterns,cd,fit,quotes}
\usetikzlibrary{arrows.meta}
\usetikzlibrary{intersections}
\usetikzlibrary{calc}
\usetikzlibrary{bending,decorations.markings}

\definecolor{darkred}{rgb}{0.7,0,0} 
\newcommand{\defncolor}{\color{darkred}}
\newcommand{\defn}[1]{{\defncolor\emph{#1}}} %

\newtheorem{lemma}{Lemma}[section]

\DeclarePairedDelimiter{\ab}{\lvert}{\rvert}
\DeclarePairedDelimiter{\nm}{\lvert\lvert}{\rvert\rvert}

\DeclarePairedDelimiter{\ang}{\langle}{\rangle}

\newcommand{\DeclareAutoPairedDelimiter}[3]{%
\expandafter\DeclarePairedDelimiter\csname Auto\string#1\endcsname{#2}{#3}%
  \begingroup\edef\x{\endgroup
    \noexpand\DeclareRobustCommand{\noexpand#1}{%
      \expandafter\noexpand\csname Auto\string#1\endcsname*}}%
  \x}

\newcommand{\sqbinom}{\genfrac{[}{]}{0pt}{}}
\newcommand{\qbinom}[2]{\sqbinom{#1}{#2}_q}

\DeclareAutoPairedDelimiter{\set}{\{}{\}}

\DeclareMathOperator{\sgn}{sgn}
\DeclareMathOperator{\spn}{span}
\DeclareMathOperator{\Mat}{Mat}
\DeclareMathOperator{\Proj}{Proj}
\DeclareMathOperator{\diag}{diag}
\DeclareMathOperator{\Stab}{Stab}

\theoremstyle{definition}
\newtheorem{definition}[lemma]{Definition}

\theoremstyle{remark}
\newtheorem{remark}[lemma]{Remark}

\theoremstyle{plain}
\newtheorem{proposition}[lemma]{Proposition}
\newtheorem{theorem}[lemma]{Theorem}

\def\sus{\subseteq}

\def\x{\times}

\def\ox{\otimes}

\def\F{\mathbb{F}}
\def\A{\mathbb{A}}
\renewcommand{\P}{\mathbb{P}}

\def\mc#1{\mathcal{#1}}
\def\mb#1{\mathbf{#1}}
\def\lt{\left}
\def\rt{\right}

\usepackage[colorinlistoftodos]{todonotes}

\begin{document}
\title{Codes on varieties of projectors}
\author[A. Bingham]{Aram Bingham}\address[A.~Bingham]{Departamento de Matem\'aticas, Universidad de Chile, 3425 Las Palmeras, Ñuñoa, Santiago, Chile}
\email{\textcolor{blue}{aram@matmor.unam.mx}}

\author[S. R. Ghorpade]{Sudhir R. Ghorpade}\address[S.~R.~Ghorpade]{Department of Mathematics, Indian Institute of Technology Bombay, Powai, Mumbai 400\,076, India}
\email{\textcolor{blue}{srg@math.iitb.ac.in}}

\date{\today}
\begin{abstract}
    A variety of projectors is a homogeneous space for the general linear group $GL_m$ of the form \hbox{$GL_m/(GL_l \x GL_{m-l})$.} These varieties bear a close relationship with Grassmannian varieties which, taken over finite fields, are a source of interesting algebraic geometric codes with desirable parameters. We use this relationship to determine the basic parameters of codes constructed from the projective systems associated to varieties of projectors. These codes possess an improved rate when compared to the codes of double Grassmannian varieties, in which varieties of projectors arise as open subsets. In the course of obtaining these results, we also provide an alternative proof of the minimum distance of Grassmann codes, first given by Nogin.
\end{abstract}
\maketitle

\section{Introduction}
Grassmann codes are among the most studied examples of algebraic geometry codes constructed from high-dimensional varieties. Features that makes these codes tractable objects of study include that they arise as homogeneous spaces for the general linear group, $GL_m$, and that their points correspond directly to linear algebraic constructions. There has been considerable recent interest in Grassmann and related Schubert codes \cite{dattaDutta26, dattaDuttaJohnsen26, khanejaSingh26} and some important questions have been resolved. However, several significant open questions (including understanding their weight spectra \cite{nogin97, kaipaPillai12}, generalized Hamming weights \cite{nogin96, ghorpadeLachaud00}, and 
automorphisms of arbitrary Schubert codes \cite{ghorpadeKaipa13}, remain open. At any rate, the interest spurred by the initial study of Grassmann codes suggests that new and interesting codes may be discovered by investigating related varieties such as algebraic groups, their homogenous varieties, and embeddings; see, for example, \cite{can_GLn, canJoshuaRavindra}.

In this article, we consider algebraic geometry codes constructed from a \emph{variety of projectors} (or \emph{variety of idempotents}). Our work builds off techniques used for the study of Grassmann codes, as well as classical constructions like the tensor product of linear codes, which describes codes arising from products of varieties like \emph{double Grassmannian varieties}. Varieties of projectors can be realized as open subsets of double Grassmannian varieties, as we will describe below.
We introduce the varieties of projectors after recalling the construction of Grassmann codes in Section~\ref{sec:grass}.

The essential parameters of a (linear) code are the following:
\begin{itemize}
    \item Its \defn{length} $n$, which is the length of any codeword as a tuple of elements from $\F_q$. For a linear code this is the dimension of the vector space in which the code sits as a subspace.
    \item Its \defn{log-cardinality} $k$, which is the log (base $q$) of the number of codewords. For a linear code, this is the same as the dimension of the code as a subspace of $\F_q^n$.
    \item Its \defn{minimum distance $d$}, which is the minimum number of components in which any two codewords differ, that is the minimum distance between codewords in the \emph{Hamming metric}. This is the same as the minimum number of non-zero entries in any given codeword.
\end{itemize}
Our main results establish these parameters for varieties of projectors. Along the way, we provide a reformulated proof of the minimum distance parameter for Grassmann codes, given by Nogin in \cite{nogin96}.

In order to compare codes, it is also useful to construct the other parameters such as the \defn{rate} of the code, $R:=k/n$, or the \defn{relative minimum distance} $D:=d/n$. We will discuss these parameters for varieties of projectors and give some comparative analysis in Section~\ref{sec:disc}. For background material on algebraic geometry codes, we refer to the text \cite{TVN1}. Chapter 11 of \cite{TVN2} provides additional background on codes from higher dimensional varieties and Grassmann codes in particular.

\section{Grassmann varieties and codes} \label{sec:grass}
\subsection{Basic constructions and parameters}
Let $\F_q$ be the finite field with $q$-elements, and $V$ a vector space over $\F_q$ of dimension $m$. Then the \defn{Grassmannian variety} $G(l,m)$ is a projective variety of dimension $l(m-l)$ whose $\F_q$-rational points correspond to $l$-dimensional subspaces of $V$. It is well known that the number of such subspaces is equal to the $q$-binomial coefficient, 
\[\ab{G(l,m)}=\qbinom{m}{l}=\frac{(q^m-1)(q^m-q)\cdots(q^m-q^{l-1})}{(q^l-1)(q^l-q)\cdots (q^l-q^{l-1})}.\]
The \emph{Pl\"ucker embedding} identifies $G(l,m)$ as a subvariety of the projective space $\P^{\binom{m}{l}-1}$ over $\F_q$. The Grassmannian can also be identified as a quotient of the set of full rank $l \x m$ matrices under the left multiplication action by $GL_l(\F_q)$. This perspective allows us to obtain \defn{Pl\"ucker coordinates} as the set of all $l \x l$-minors on matrix representatives of points in $G(l,m)$. That is, we define 
\[I(l,m):=\set{\alpha=(\alpha_1,\dots,\alpha_l) \mid 1\leq \alpha_1<\alpha_2<\dots <\alpha_l\leq m},\]
and for any such $\alpha\in I(l,m)$, we have the Pl\"ucker coordinate on $A=(a_{ij})\in \Mat_{l\x m}$,
\[p_\alpha:=\det(a_{i\alpha_j})_{1\leq i,j \leq l}.\]
The Pl\"ucker embedding identifies the Grassmannian $G(l,m)$ with its image in a projective space of dimension $\binom{m}{l}-1$ as a set of $\qbinom{m}{l}$ \emph{nondegenerate} points, meaning no hyperplane of $\P^{\binom{m}{l}-1}$ contains all points of $G(l,m)$.  It is an example of a \emph{nondegenerate $[\qbinom{m}{l}, \binom{m}{l}]_q$ projective system} (see \cite[Ch. 1]{TVN1}). Such systems are equivalent to classes of linear $[\qbinom{m}{l}, \binom{m}{l}]_q$ codes, as we now recall. 

A \defn{linear $[n,k]_q$ code} is a vector subspace of $\F_q^n$ of dimension $k$. Two codes $C$ and $C'$ are said to be equivalent if there is a monomial matrix $A\in GL_n(\F_q)$ such that $A\cdot C=C'$. A linear code is said to be \defn{nondegenerate} if it is not contained in any coordinate subspace $\F_q^{n-1}\sus \F_q^n$. An \defn{$[n,k]_q$ projective system} is a multiset of $n$ points $\set{P_1,\dots,P_n}$ in $\P(U)$, where $U$ is a $k$-dimensional vector space. We say that a system is nondegenerate if not all points are contained in a hyperplane of $\P(U)$; note that this last requirement imposes $n\geq k$. Two projective systems $\mc{P}$ and $\mc{P'}$ are said to be equivalent if there is a element of $g\in PGL_k(\F_q)$ such that $g\cdot \mc{P}=\mc{P'}$. 

Equivalence classes of nondegenerate projective systems and linear codes are equivalent through the following map \cite[Theorem 1.1.6]{TVN1}. Lift the points $P_i\in \mc{P}$ to vectors $u_i\in U$ in an arbitrary way. Fixing a basis for $U$ (and its dual basis in $U^*$), form the $n \x k$ matrix whose rows are the $u_i$. This matrix then defines a linear map $\phi: U^*\to \F_q^n$ whose image will be a $k$-dimensional subspace not contained in any coordinate hyperplane, as non-degeneracy of $\mc{P}$ implies this matrix is full rank.

In the case of the Grassmannian, the vector space $U$ can be identified with the exterior power $\Lambda^l(V)$ with basis given by the $l$-fold wedge products of standard basis vectors $e_{\alpha_1}\wedge\dots \wedge e_{\alpha_l}$. As points in $G(l,m)$ can be represented (uniquely up to scalar multiple) by \defn{decomposable} elements $v_1\wedge \dots \wedge v_l\in U=\Lambda^l(V)$, and $U^*$ can be identified with $\Lambda^{m-l}(V)$, the natural pairing $\Lambda^l(V)\x \Lambda^{m-l}(V)\to \F_q$ provides the map $\phi$ of the previous paragraph by evaluating at all points of $G(l,m)$. As distinct representatives of points in $G(l,m)$ differ only by scalar multiples, it is clear that the codes that result from reordering points or choosing distinct representatives are equivalent under multiplication by a monomial matrix. We denote by $C(l,m)$ the class of the of the code obtained from the points of the Grassmannian $G(l,m)$ and call it the \defn{Grassmann code}.

It is a classical fact that
\[ n=\ab{G(l,m)}=\qbinom{m}{l}=\frac{(q^m-1)(q^m-q)\cdots (q^m-q^{l-1})}{(q^l-1)(q^l-q)\cdots (q^l-q^{l-1})}.\]
Together with $k=\binom{m}{l}$ via the Pl\"ucker embedding, it only remains to discuss the minimum distance of $C(l,m)$.

\subsection{Minimum distance and weights}

Given a codeword $c=(c_1,\dots,c_n)\in C \sus \F_q^n$, the \defn{weight} of $c$ is 
\[\nm{c}:=\ab{\set{i \mid c_i \neq 0}}.\]

\begin{definition}
The \defn{minimum distance} of a linear $[n,k]_q$ code $C$ is the minimum weight (number of non-zero entries) of any non-zero codeword $c\in C$. Equivalently, this is the minimum number of points (counted with multiplicity) of a projective $[n,k]_q$ system outside of any hyperplane ${H}\sus \P^{k-1}$.
\end{definition}

A linear $[n,k]_q$ code (or $[n,k]_q$ projective system) of minimum distance $d$ is called a \defn{linear $[n,k,d]_q$ code} (or \defn{$[n,k,d]_q$ projective system}, respectively). This notion is well defined on equivalence classes of linear codes/projective systems.

After recalling some further preliminary material, we will present a proof of the minimum distance of a Grassmann code which differs from the original proof by Nogin \cite{nogin96}.  Elements of $\Lambda^j(V)$ are called \defn{$j$-forms}.  A non-zero $l$-form $\omega \in \Lambda^l(V)$ is said to be \defn{$i$-decomposable} if there are linearly independent vectors $v_1,\dots,v_i$ such that $\omega =v_1\wedge,\dots \wedge v_i \wedge \rho$ for some $\rho\in \Lambda^{l-i}(V)$. In the literature on exterior algebras and Grassmann codes, an $l$-decomposable $l$-form is often simply said to be ``decomposable."

\begin{definition}
We say that  $\omega\in \Lambda^l(V)$ is \defn{strictly $i$-decomposable} if it is $i$-decomposable but not $(i+1)$-decomposable. Denote the set of strictly $i$-decomposable vectors in $\Lambda^j(V)$ by $\mc{S}_{i,j}$. 
\end{definition}
It is clear that 
\begin{equation}\label{eq:j-form decomp}
    \Lambda^j(V)=\set{\mb{0}}\cup \lt(\bigsqcup_{i=0}^j \mc{S}_{i,j}\rt).
\end{equation} 
Note also that $\mc{S}_{0,1}=\varnothing$ so $\mc{S}_{1,1}$ can be identified with $ V-\set{\mb{0}}$. The next lemma is a version of what is sometimes called ``Cartan's lemma."
\begin{lemma}\label{lem:cartan}
    Let $\omega\in \Lambda^j(V)$. Then for any non-zero $v\in V$, $v\wedge \omega=\mb{0}$ if and only if $\omega$ can be written as $\omega=v\wedge \rho$ for some $\rho\in \Lambda^{j-1}(V)$ (if $j=1$, $\omega=cv$ for some $c\in \F_q$).
\end{lemma}
\begin{proof}
    Observe that the claim is easily checked if $\omega=\mb{0}$, so we can assume it is non-zero. Extend $v$ to a basis $\set{e_1,\dots, e_m}$ for $V$ with $v=e_1$. Then a basis for $\Lambda^j(V)$ consists of $j$-fold wedge products of distinct $e_i$'s. In this basis, it is clear that $v\wedge \omega=\mb{0}$ implies that the expansion of $\omega$ has coefficients equal to zero for any basis element that does not contain $e_1$. Thus, we can factor $e_1=v$ out of the terms with non-zero coefficient and write $\omega=v\wedge \rho$. If $j=1$, this means only $v=e_1$ has non-zero coefficient and $\omega$ is a scalar multiple of $v$ .  The other direction is immediate by definition of the wedge product.
\end{proof}

\begin{lemma}\label{lem:dim V omega}
    Let $\omega\in \mc{S}_{i,j}$ for some $0\leq i\leq j$ and let $V_\omega:=\set{v\in V \mid v\wedge\omega=\mb{0}}$. Then $V_{\omega}$ is an $i$-dimensional vector subspace of $V$, spanned by any linearly independent set $\{v_1,\dots, v_i\}$ such that $\omega=v_1\wedge \dots \wedge v_i \wedge \rho$ for some $\rho \in \Lambda^{j-i}(V)$.
\end{lemma}
\begin{proof}
    It is easy to see that $V_\omega\sus V$ is a subspace, noting that it is closed under vector addition and scalar multiplication. Supposing that $\omega\in \mc{S}_{i,j}$ so we can write $\omega=v_1\wedge \dots \wedge v_i \wedge \rho$ for some $\rho \in \Lambda^{j-i}$, we immediately see that the linearly independent set $\set{v_1,\dots, v_i}\sus V_{\omega}$, so $\dim V_\omega\geq i$. If $j=1$, then $\omega$ is composed of a single vector so $i=1$, and $v\wedge\omega=\mb{0}$ if and only if $v$ and $\omega$ are scalar multiples, meaning $\dim V_\omega=1$ as claimed. We henceforth assume $j>1$.
    
    Suppose now $\dim V_\omega>i$. Then there must be some vector $v\not\in \spn\set{v_1,\dots, v_i}$ such that $v\wedge \omega =v\wedge \rho= \mb{0}$.  Hence we can construct a basis $\set{v_1,\dots, v_i,v_{i+1}=v, \dots ,v_n}$ and express $\omega$ and $\rho$ in this basis. But now by Lemma~\ref{lem:cartan}, we can write $\omega=v_1\wedge \dots \wedge v_{i+1}\wedge \rho'$ for some $\rho'\in \Lambda^{j-i-1}$  so $\omega$ is $(i+1)$-decomposable. This contradicts the assumption that $\omega\in \mc{S}_{i,j}$, so it must be that $\dim V_\omega=i$.
\end{proof}

Note that the previous lemma together with the disjoint decomposition \eqref{eq:j-form decomp} allows us to characterize the $\omega\in \mc{S}_{i,j}$ as exactly the non-zero $j$-forms for which $V_\omega$ is $i$-dimensional. Denote by $\ang{l}_q:=(q^l-1)(q^l-q)\cdots (q^l-q^{l-1})$, which is the number of ordered bases of $\F_q^l$.

\begin{proposition}\label{prop:grassmann weights}
    Let $\omega \in \mc{S}_{i,m-l}$, with associated Grassmann codeword $c_{\omega}$. Then 
    \[\nm{c_\omega}\geq\frac{(q^m-q^i)(q^m-q^{m-l+1})\cdots (q^m-q^{m-1})}{(q^l-1)(q^l-q)\cdots (q^l-q^{l-1})}=\frac{q^m-q^i}{q^m-q^{m-l}}q^{l(m-l)}\geq q^{l(m-l)}.
    \]
\end{proposition}
\begin{proof}
    For $L\in G(l,m)$, we will denote by $f_L$ an arbitrary Grassmann representative $f_L=u_1\wedge \dots \wedge u_l\in \Lambda^{l}(V)$. Since $\omega \in \mc{S}_{i,m-l}$ we can write $\omega=v_1\wedge\dots \wedge v_i \wedge \rho$ with $\rho \in \Lambda^{m-l-i}$. Then we can construct an element $L$ with $\omega\wedge f_L\neq \mb{0}$ as follows, selecting linearly independent vectors $u_1,\dots,u_l$  and considering the sequence of forms 
    \[\omega_j:=\omega\wedge u_1\wedge \dots \wedge u_j, \qquad 1\leq j \leq l.\]
    First choose $u_1$ to be some vector outside $W_\omega$. There are $q^m-q^i$ such choices. Then we must choose $u_2$ to be some vector outside $W_{\omega_1}$. By construction, $\omega_1$ is $(i+1)$-decomposable but it may be strictly $r$-decomposable for some $i+1\leq r\leq m-l+1$, depending on $\rho$ and our choice of $u_1$. Thus, we have at least $(q^m-q^{m-l+1})$ choices for $u_2$. By similar reasoning, there are at least $(q^m-q^{m-l+j})$ choices for $u_j$ for each $1<j\leq l$, accounting for the numerator of the above formula. We must then divide by the number of ordered bases $\ang{l}_q$ for the constructed $l$-plane $L$, accounting for the denominator. 
\end{proof}
\begin{theorem}[{\cite[Theorem 2]{nogin96}}] \label{theorem:nogin-d}
Let $C(l,m)$ be the Grassmann code associated to the Grassmannian variety $G(l,m)$ over $\F_q$. Then $C(l,m)$ has minimum distance $d=q^{l(m-l)}$.    
\end{theorem}
\begin{proof}
        From the decomposition $\eqref{eq:j-form decomp}$, any non-zero codeword $c_\omega\in C(l,m)$ is obtained from a form $\omega\in\mc{S}_{i,m-l}$ for some $0\leq i \leq m-l$. From Proposition~\ref{prop:grassmann weights}, the weight of a form in $\mc{S}_{i,m-l}$ is  bounded below by a function that is decreasing in $i$, with $0\leq i \leq m-l$. Thus the weight of a codeword $c_\omega$ is minimized when $i=m-l$, in which case the inequality of Proposition~\ref{prop:grassmann weights} becomes an equality which simplifies to $\nm{c_\omega}=q^{l(m-l)}$. Hence, this is the minimum distance.
\end{proof}

From this proof, it is also evident that the weight of a codeword $c_\omega$ is strictly greater than $d$ if $\omega\in\mc{S}_{i,m-l}$ for $i\neq m-l$. Thus we also recover that the number of minimum distance codewords is given by the number of decomposable $(m-l)$-forms, namely $(q-1)\qbinom{m}{l}$ \cite[Corollary, p. 5]{nogin96}.

\begin{remark}
    We view the approach taken above as slightly more direct than the inductive proof of \cite{nogin96}, but there remains an obstacle to its use in applications like obtaining a full description of the weight spectrum of $G(l,m)$. For this we would need to know, for instance, which choices of $u_1$ yield an $r$-decomposable $\omega_1$ for each $r$ and given $\omega$, which then depends on the classification of $(m-l)$-forms. This classification is described for some special cases in \cite{nogin96, nogin97, kaipaPillai12} and references therein.
\end{remark}

\subsection{Double Grassmannians} \label{sec:dg}
We can also construct codes from double Grassmannian varieties $G(l,m)\x G(r,s)$ as follows. Consider the product of Pl\"ucker embeddings that realizes $G(l,m)\x G(r,s)$ as a subvariety of $\P^{a-1}\x \P^{b-1}$ for $a=\binom{m}{l}$ and $b=\binom{r}{s}$. We then compose this with the Segre embedding $\P^{a-1} \x \P^{b-1} \to \P^{ab-1}$ which has coordinates 
\begin{equation}\label{eq:DG-coords}
     [p_{\alpha_0}t_{\beta_0}:p_{\alpha_0}t_{\beta_1}:\dots :p_{\alpha_0}t_{\beta_b}:p_{\alpha_1}t_{\beta_0}:\dots :p_{\alpha_1}t_{\beta_b}:\cdots \cdots :p_{\alpha_a}t_{\beta_0}:\dots :p_{\alpha_a}t_{\beta_b} ].
\end{equation}
\begin{lemma}\label{lem:DG-nondegen}
    The image of $G(l,m)\x G(r,s)$ in $\P^{ab-1}$ is nondegenerate. That is, it is not contained in any hyperplane of $\P^{ab-1}$.
\end{lemma}
\begin{proof}
    A projective hyperplane is the vanishing set of a homogeneous linear form in the $ab$ coordinates of the Segre embedding. Let $\tilde{H}$ be a hyperplane in $\P^{ab-1}$, and identify $G(l,m)\x G(r,s)$ with its image in $\P^{ab-1}$. If $G(l,m) \x G(r,s)$ were contained in $\tilde{H}$, then in particular so would 
    \[X:=G(l,m) \x \set{pt}=\set{x\in G(l,m) \x G(r,s) \mid t_{\beta_i}=0\ \forall i\geq 1}.\]
    But then we could identify the vanishing of the coordinates $t_{\beta_i}$, $1\leq i \leq b$ with $\P^a$ and $X$ with $G(l,m)\sus \P^a$, so that $G(l,m)$ would be contained in the restriction of the linear form that defines $\tilde{H}$ to this copy of $\P^a$. This contradicts that the ordinary Pl\"ucker embedding is nondegenerate. 
\end{proof}

Letting $V\cong \F_q^m$ and $W\cong \F_q^s$, we can consider $\P^{ab-1}$ as $\P(U)$ for $U=\Lambda^l(V) \ox \Lambda^r(W)$. Then the dual space is
\[U^*=(\Lambda^l(V) \ox \Lambda^r(W))^*\cong \Lambda^{m-l}(V) \ox \Lambda^{s-r}(W).\]
Lemma~\ref{lem:DG-nondegen} and injectivity of the Segre embedding immediately give us the following.
\begin{lemma} \label{lem:non dg double grassmann}
    The nondegenerate projective system defined by the double Grassmannian variety $G(l,m)\x G(r,s)$ under the Segre embedding defines an $[n,k]_q$ code with parameters
    \[ n=\qbinom{m}{l}\cdot \qbinom{s}{r} \qquad \text{and}\qquad k=ab=\binom{m}{l}\binom{s}{r}.\]
\end{lemma}

Next we look at minimum distance of the nondegenerate \defn{double Grassmann code} corresponding to the projective system of Lemma~\ref{lem:non dg double grassmann}, which we denote $C(l,m; r,s)$.

\begin{proposition}\label{prop:dg min dist}
    Let $\delta_1=l(m-l)$ and $\delta_2=r(s-r)$. Then the code $C(l,m;r,s)$ associated to the double Grassmannian \hbox{$G(l,m) \x G(r,s)$} over $\F_q$ has minimum distance $d=q^{\delta_1+\delta_2}$.
\end{proposition}
\begin{proof}
    Using the notation above, a code word $c\in C(l,m;r,s)$ is obtained by evaluating a tensor $\omega \ox \tau\in \Lambda^{m-l}(V) \ox \Lambda^{s-r}(W)$ at all tensors $f_L\ox f_R$, where $f_L\in \Lambda^l(V)$ represents a subspace $L\in G(l,m)$ and $f_R\in \Lambda^R(W)$ represents $R\in G(r,s)$, via the natural pairing. The coordinate of $c$ corresponding to a pair $(L,R)$ is zero exactly when either one of these factors is zero, so the number of non-zero coordinates for a given $\omega \ox \tau$ is exactly the number of pairs such that $\omega\wedge f_L\neq 0$ and $\tau \wedge f_R \neq 0$. However, the choices of $L$ and $R$ are independent so if $c$ is given by the tensor $\omega\ox \tau \neq 0$, then 
    \[\nm{c}=\ab{\set{L\in G(l,m) \mid \omega \wedge f_L\neq 0}}\cdot\ab{\set{R\in G(r,s) \mid \tau \wedge f_R \neq 0}}. \]
    This value is minimized exactly when both factors are minimized. By Theorem~\ref{theorem:nogin-d}, the minimum distance of $C(l,m;r,s)$ is then $q^{\delta_1}\cdot q^{\delta_2}=q^{\delta_1+\delta_2}$ as claimed.
\end{proof}
In summary, the projective system associated with the double Grassmannian $G(l,m) \x G(r,s)$ in $\P^{ab-1}$ gives a nondegenerate linear code with parameters
\[n=\qbinom{m}{l}\qbinom{s}{r}, \qquad k=\binom{m}{l}\binom{s}{r},\qquad d=q^{l(m-l)r(s-r)}.\]
These arguments generalize easily to any $N$-fold product of Grassmannian varieties mapped into some $\P^k$ via the composition of Segre and Pl\"ucker embeddings, with parameters always equal to the product of the individual factor parameters.

\begin{remark}
    All the results of this subsection also follow by recognizing the double Grassmann code as that constructed by the \emph{tensor product} of the respective Grassmann codes, $C(l,m)$ and $C(r,s)$. See \cite[p. 44]{TVN1} for a general description of this construction. It follows analogously that to obtain parameters for codes constructed from any $N$-fold product of (Grassmannian) varieties, that one only needs to multiply the parameter values of each component. 
\end{remark}

\section{Varieties of Projectors}
\subsection{Background, length, and log-cardinality}
A variety of projectors can be constructed in several ways as we now discuss. In view of the previous subsection, the most direct way is as a certain hyperplane section of a double Grassmannian of the form $G(l,m)\x G(m-l,m)$. We also review a useful homogeneous space viewpoint, following Musili \cite{musili91a, musili91b}.

The group $GL_m=GL_m(\F_q)$ acts on $\Mat_{m \x m}=\Mat_{m \x m}(\F_q)$ by conjugation with orbits in correspondence with possible Jordan forms of matrices. If we consider only \defn{projection matrices} (or ``idempotents," i.e. those satisfying $A^2=A$), then such matrices can only have eigenvalues of $0$ or $1$ and are diagonalizable, as any basis for the subspace onto which $A$ projects gives a set of linearly independent eigenvectors for $\lambda=1$, and the set of vectors of the form  $\set{v-Av \mid v\in \F_q^m}$ defines a complementary subspace consisting of eigenvectors for $\lambda=0$. We then denote 
$\mc{O}(l,m):=
GL_m\cdot A_l$, the orbit containing the matrix \[A_l:=\diag(\overbrace{1,\dots,1}^l, \overbrace{0 ,\dots, 0}^{m-l})\]
and call it the \defn{variety of projectors of rank $l$} in $\Mat_{m\x m}$. Letting $G=GL_m$, it is easy to calculate that under the conjugation action \[K:=\Stab_G(A_l)\cong GL_l \x GL_{m-l}\]
which can be realized in coordinates as the subgroup of $GL_m$ consisting of block diagonal matrices of the form 
\[ \begin{bmatrix}
    A & 0 \\
    0 & B
\end{bmatrix}\]
where $A$ and $B$ are invertible $l \x l$ and $(m-l) \x (m-l)$ matrices, respectively. This allows us to identify $\mc{O}(l,m)$ with the quotient $G/K$, which is then a smooth affine subvariety of $\Mat_{m \x m}\cong \A^{m^2}_{\F_q}$.

Observe that $K$ is the intersection of the parabolic subgroups $P$, $P^-$ which are block upper- and lower-triangular, respectively. That is
\[P=\set{g\in GL_m \mid g=\begin{bmatrix}
    A & U \\ 
    0 & B    
\end{bmatrix}}
\qquad \text{and} \qquad 
P^-=\set{g \in GL_m\mid g= 
\begin{bmatrix}
    A & 0 \\
    U & B
\end{bmatrix} },
\]
where $U$ is an arbitrary $l\x (m-l)$ ($(m-l)\x l)$, respectively) matrix.
In fact, $K$ is the \defn{Levi factor} of each parabolic subgroup, meaning we have Levi decompositions $P=K\ltimes R_u(P)$ and $P^-=K \ltimes R_u(P^-)$, where $R_u(P)$ denotes the unipotent radical 
\[ R_u(P)=\set{\begin{bmatrix}
    I_l & U \\
    0 & I_{m-l}
\end{bmatrix} \mid U\in \Mat_{l\x(m-l)}},\]
and similarly for $R_u(P^-)$ \cite[11.21]{borelLAG}. Since $K=P\cap P^-$, the map 
\[ \phi: G/K \to G/P \x G/P^-\]
is a monomorphism of algebraic varieties. This gives us a convenient way to represent points in $G/K\cong \mc{O}(l,m)$, as we now describe. 

Elements of $G/P$ (or cosets $gP$) can be represented by the first $l$ columns of a matrix $g\in GL_m(\F_q)$. The span of these columns determines the associated $l$-dimensional subspace $L\in G(l,m)\cong G/P$. Similarly, elements of $G/P^-\cong G(m-l,m)$ are determined by taking the span of the last $(m-l)$ columns of a matrix $g$ in coset $gP^-$. We then write $g = [g_L\, |\, g_R]$ where $g_L$ and $g_R$ denote these respective submatrices. Abusing notation, we write $L_g:=\spn(g_L)$ and $R_g:= \spn(g_R)$ to mean the span of the respective column vectors of these matrices. This yields the following description of the variety of projectors. 

\begin{lemma}\label{lem:G/K-lin-alg-description}
    As sets, 
\[G/K=\mc{O}(l,m)=\set{(L,R) \mid L\in G(l,m),\ R\in G(m-l,m)\text{ and }V=L+R}.\]
\end{lemma}
\begin{proof}
 
  Given $g=[L_g | R_g]$ as above, it is clear that $L_g$ and $R_g$ are invariant on the coset $gK$. Since $G/K\to G/P \x G/P^-$ is injective, we can identify $gK\in G/K$ with the pair of subspaces $(L_g, R_g)$. However, these pairs come from invertible matrices, so every point in the image has a matrix representative whose columns are a basis for the $m$-dimensional ambient space $V$. Hence, every vector $v\in V$ can be written as the sum of a vector in $L_g$ and a vector in $R_g$.

    Alternatively, a projection map in $\mc{O}(l,m)$ is completely determined by an $l$-dimensional eigenspace $L$ for $\lambda=1$ and an $(m-l)$-dimensional eigenspace $R$ for $\lambda=0$ such that $L+R=V$. It is clear that distinct choices of basis for $L$ and $R$ amount to distinct matrix representatives for the coset $gK$.  
\end{proof}

Let $\delta=l(m-l)$ and $a=\binom{m}{l}$. Composing the map $\phi$ with the product of Pl\"ucker embeddings on each Grassmannian, we obtain $G/K$ as a set of points in $\P^{a-1}\x \P^{a-1}$. Applying the Segre embedding to this product and taking the image of $G/K$, we have a projective system inside $\P^{a^2-1}$. This perspective allows us to reformulate Lemma~\ref{lem:G/K-lin-alg-description} as follows.

\begin{lemma}[{\cite[Proposition 4]{musili91a}}]
\label{lem:G/K-det-description}
    The map $\phi:G/K \to G/P \x G/P^-\sus \P^{a^2-1}$ is an open immersion, with image given by the non-vanishing of the determinant.
 \end{lemma}
 \begin{proof}
We repeat here the main idea of the proof of this result given in \cite{musili91a} as it will be useful in what follows. As in \eqref{eq:DG-coords}, coordinates on $\P^{a^2-1}$ are given by products of individual Pl\"ucker coordinates on each factor of $G/P \x G/P^-$. A point \hbox{$(L,R)\in G/P \x G/P^-$} lies in the image of $G/K$ exactly when its pre-image can be represented by an invertible matrix $g=[g_L\, |\, g_R]$ with $\spn{g_L}=L$ and $\spn(g_R)=R$. Thus, 
\[\phi(G/K)=\set{(L,R) \mid \det([g_L\, | \, g_R])\neq 0}\]
where $g_L$ and $g_R$ are matrices whose columns consist of any basis for $L$ and $R$, respectively. 

Recalling the notation of \Cref{sec:dg}, given $\alpha \in I(l,m)$ we let $\hat{\alpha}\in I(m-l,m)$ be the increasing sequence of indices $i\in [m]$ which do not appear in $\alpha$. Since Pl\"ucker coordinates are minors of the matrix $g$, we can write its determinant as 
\[\det(g)=\sum_{\alpha\in I(l,m)} \sgn(\sigma_\alpha) p_{\alpha}(g_L)t_{\hat{\alpha}}(g_R)\]
where $\sigma_\alpha=(\alpha, \hat{\alpha})$ is the permutation of the symmetric group $\mc{S}_m$ whose one-line notation is obtained by concatenating the entries of $\alpha$ and $\hat{\alpha}$. Written in this way, $\det$ determines a hyperplane on $\P^{a^2-1}\cong \Proj(\F[p_{\alpha_0} t_{\beta_0},\dots, p_{\alpha_a}t_{\beta_a}])$, and the image of $G/K$ is then the intersection of $G/P \x  G/P^-$ with the complement of the $\det=0$ hyperplane. Hence, it is an open subset.
\end{proof}

Note that both $G/K$ and $G(l,m)\x G(m-l,m)$ have dimension $2\delta$. However, $G/K$ is an affine variety, as can be seen from the fact that it is determined by the homogeneous ideal of $G(l,m)\x G(m-l,m)$ restricted to a hyperplane complement. Another presentation of the defining ideal of $\mc{O}(l,m)$ is described in \cite[p. 77]{musili91a}.  We now have sufficient data to establish the basic parameters of this system.

\begin{lemma}\label{lem:nk-AIII-code}
    Consider the embedding of $G/K$ in $\P^{a^2-1}$ described above. Then:
    \begin{enumerate}[label=(\arabic*)]
    \item This embedding is nondegenerate.
    \item The number of $\F_q$-rational points of $G/K$ is $\ab{G/K}=q^{\delta}\qbinom{m}{l}.$    \end{enumerate}
    Thus, $G/K\hookrightarrow \P^{a^2-1}$ is a nondegenerate $[n,k]_q$ projective system for $n=q^{\delta}\qbinom{m}{l}$ and $k=\binom{m}{l}^2$. 
\end{lemma}
\begin{proof}
    By Lemma~\ref{lem:G/K-det-description}, $\phi(G/K)$ is an open subset of $G/P\x G/P^-$, so if it were contained in a hyperplane of $\P^{a^2-1}$, so would its closure. But we know from Lemma~\ref{lem:DG-nondegen} that $G/P \x G/P^-$ is nondegenerate so this is impossible, showing part (1).

    The point count comes from Levi decomposition which provides the fibration sequence
    \[R_u(P)\hookrightarrow G/K \to G/P. \]
    That is, as sets 
    \[ G/K =  R_u(P) \x G/P. \]
    Since elements of $R_u(P)$ are in correspondence with $l\x (m-l)$ matrices, we have $\ab{G/K}= \ab{R_u(P)}\ab{G/P}=q^\delta \qbinom{m}{l}$ as desired.
\end{proof}
\begin{remark}
Note that by Proposition~\ref{prop:dg min dist}, the number of points of $G(l,m)\x G(m-l,m)$ in any hyperplane complement is always at least $q^{2\delta}\leq q^\delta\qbinom{m}{l}$. Thus we see that the determinant hyperplane in general  contains fewer points of this double Grassmannian than a hyperplane determined by the tensor of two decomposable forms.
\end{remark}
\begin{remark}\label{rk:AIII}
    Over algebraically closed fields $\F$ of characteristic not equal to 2, the homogeneous space {$$G/K=GL_m(\F)/(GL_l(\F) \x GL_{m-l}(\F)) $$}is known as a \defn{symmetric variety of type AIII}. Furthermore, the natural projection map $\pi:G/K \to G/P$ gives the structure of an affine bundle; for details see \cite{binghamCan20}. By results of \cite{matsuki79}, such varieties are \defn{spherical}, meaning a Borel subgroup of $G$ acts on $G/K$ with finitely many orbits, as is the case for (partial) flag varieties $G/P$ for $P$ parabolic. This fact has motivated a substantial part of their study. By results of \cite{littelman94}, $G(l,m)\x G(r,m)$ is also spherical as a $GL_m$-variety for any $l, r$. If $m\neq s$, double Grassmannians are spherical for $GL_m \x GL_s$ (similarly for $N$-fold products), though not usually for a single general linear group. For other related work, see \cite{MWZ99, stembridge03}.
\end{remark}
\begin{definition}
    Let $Z(l,m)$ denote the code obtained from the nondegenerate projective system described in Lemma~\ref{lem:nk-AIII-code}. In view of Remark~\ref{rk:AIII}, we call this code a \defn{type AIII code}.
\end{definition}

\subsection{Minimum distance}
Next we compute the minimum distance $d$ for $Z(l,m)$, which is more intricate but will use ideas from the proof for (double) Grassmann codes. We assume henceforth that $l\leq m-l$, without loss of generality.

Let $U=\Lambda^l(V) \ox \Lambda^{m-l}(V)$ so that $U^*=\Lambda^{m-l}(V) \ox \Lambda^{l}(V)$. An element $\omega\ox\tau\in U^*$ is called an \defn{$(m-l,l)$-form}. By analogy with \eqref{eq:j-form decomp}, we have a decomposition
\begin{equation}\label{eq: bidecomp}
    U^*=\set{\mb{0}}\cup \lt(\bigsqcup_{s=0}^{m-l}\bigsqcup_{t=0}^l  \mc{S}_{s,m-l} \ox \mc{S}_{t,l}\rt).  
\end{equation}
Fixing $l$ and $m$ for the remainder of this section, we may denote $\Delta_{s,t}:= \mc{S}_{s,m-l} \ox \mc{S}_{t,l}$. We say that $\omega \ox \tau\in \Delta_{s,t}$ is \defn{strictly $(s,t)$-decomposable}. Elements of $\Delta_{m-l,l}$ can be said to be simply \defn{bidecomposable}.

Further let $(L_0,R_0)\in G(l,m) \x G(m-l, m)\subset \P(U)$. Then $L_0$ has a (decomposable) Grassmann representative $\tau_0:=\tau_{L_0}\in\Lambda^l(V)$ and $R_0$ has representative $\omega_0:=\omega_{R_0}\in \Lambda^{m-l}(V)$ obtained by taking a wedge product of the vectors in any basis for each respective subspace. Thus, for any fixed $(L_0, R_0)$, we can (arbitrarily) lift these bases to an element 
\[\omega_{0}\ox \tau_{0}\in U^* \]
such that each of $\omega_0$ and $\tau_0$ are decomposable in $\Lambda^l(V)$ and $\Lambda^{m-l}(V)$, respectively.

Towards establishing the minimum weight of an element of $U^*$, we first have a few preparatory lemmas. Let  $\ang{L, v_1,\dots,v_j}$ denote the vector subspace spanned by all of the vectors of $L$ together with $\set{v_1,\dots,v_j}$.

\begin{lemma}\label{lem:extendv}
    Let $L, L_0\in G(l,m)$ with $\dim (L\cap L_0)=i$. Then,
    \begin{itemize}
        \item 
    if $v\in L+L_0-(L\cup L_0)$, then $\dim (\ang{L,v} \cap \ang{L_0,v})=i+2$.
    \item if $v\not \in L + L_0$, then $\dim (\ang{L,v}\cap \ang{L_0,v})=i+1$.
    \end{itemize}
    \end{lemma}
\begin{proof}
    First suppose $v\in L+L_0-(L\cup L_0)$. Since $v\not\in L, L_0$, we have $\dim\ang{L,v}=\dim\ang{L_0,v}=l+1$. On the other hand $\ang{L,v}+\ang{L_0,v}=L+L_0$ which has dimension $2l-i$. Hence, the claimed equality follows from the basic identity
    \[\dim(\ang{L,v} \cap \ang{L_0,v}= \dim\ang{L,v}+\dim\ang{L_0,v}-\dim(\ang{L,v}+\ang{L_0,v}).\]
    The claim for $v\not\in L+L_0$ follows similarly from this equation, noting than now instead we have $\dim(\ang{L,v}+\ang{L_0,v})=2l-i+1$.
\end{proof}
\begin{lemma}
    Let $M_{i,l,m}$ denote the number of $(m-l)$-planes $R\in G(m-l,m)$ simultaneously skew to two fixed $l$-planes $L$ and $L_0$ with $\dim(L\cap L_0)=i$. Then 
    \[M_{i,l,2l-i}=\frac{\ang{l}_q}{\qbinom{l}{i}\ang{i}_q}=\frac{(q^l-1)\cdots (q^l-q^{l-1})}{(q^l-1)\cdots (q^l-q^{i-1})}=\prod_{j=i}^{l-1}(q^l-q^j).\]
    In particular, $M_{0,l,2l}=\ang{l}_q$.
\end{lemma}
\begin{proof}
     We construct an ordered basis $(f_1,\dots,f_{l-i})$ for an $R$ with $R\cap L=R\cap L_0=\mb{0}$ as follows. For $f_1$, we just choose a vector outside $L \cup L_0$. There are $q^{2l-i}-2q^l+q^i$ such choices. Since the ambient space $W$ has dimension $2l-i=\dim (L+L_0)$, it must be that $L+L_0=W$. Hence $f_1\in L+L_0-(L\cup L_0)$ and $\dim(\ang{ L, f_1}\cap \ang{L_0,f_1})= i+2$ by the previous lemma.
     
     For $f_2$, we must choose a vector outside of $\ang{ L, f_1}\cup \ang{L_0,f_1}$.  Now there are $q^{2l-i}-2q^{l+1}+q^{i+2}$ choices. Continuing in this way, we obtain $f_1,\dots,f_{l-i}$ linearly independent such that 
   \[\spn\{f_1,\dots,f_{l-i}\}\cap L= \spn\{f_1,\dots,f_{l-i}\}\cap L_0= \set{\mb{0}}.\]
    Setting $R=\spn{f_1,\dots,f_{l-i}}$ and dividing by $\ang{l-i}_q$, the number ordered bases for $R$, gives us 
    \[ M_{i,l,2l-i}=\prod_{j=0}^{l-i-1}\frac{q^{2l-i}-2q^{l+j}+q^{i+2j}}{q^{l-i}-q^j}\]
    choices of $R$. Each factor can be simplified as
    \[\frac{q^{2l-i}-2q^{l+j}+q^{i+2j}}{q^{l-i}-q^j}=\frac{q^{i+2j}(q^{2l-2i-2j}-2q^{l-i-j}+1)}{q^{l-i}-q^j}=\frac{q^{i+2j}(q^{l-i-j}-1)^2}{q^{l-i}-q^j}=q^{i+j}(q^{l-i-j}-1)=q^{l}-q^{i+j}.\]
    Reindexing the product to $i\leq j \leq l-1$ completes the proof.  
\end{proof}

\begin{lemma}\label{lem:Milm}
    Let $L, L_0\in G(l,m)$. Then the number of $(m-l)$-planes $R\in G(m-l,m)$ simultaneously skew to both $L$ and $L_0$  with $i=\dim L\cap L_0$ is 
    \[M_{i,l,m}:=\frac{\ang{l}_q}{\qbinom{l}{i}\ang{i}_q}q^{l(m-2l+i)}=M_{i,l,2l-i}q^{l(m-2l+i)}
   =q^{l(m-2l+i)}\prod_{j=i}^{l-1}(q^l-q^j).\]
   In particular, $M_{0,l,m}=\ang{l}_q q^{l(m-2l)}=q^\delta\frac{\ang{l}_q}{q^{l^2}}$.
\end{lemma}
\begin{proof}
Note that an $(m-l)$-plane $R$ skew to both $L$ and $L_0$ will necessarily have $(l-i)$-dimensional intersection with $L+L_0$ since $V/(L+L_0)$ is $(m-2l+i)$-dimensional. We can count the number of satisfying $R$ by counting  ordered bases $(f_1,\dots,f_{m-l})$ such that the first $(l-i)$ vectors belong to $L+L_0$ and the last $(m-2l+i)$ avoid this subspace, and then dividing by the number of bases of this form that give the same subspace. For a given $R$, the intersection $R\cap (L+L_0)$ is uniquely determined so we can regard the first part of this process as a choice of such an $(l-i)$-dimensional subspace of $L+L_0$, of which there are $M_{i,l,2l-i}$.

Next, we count the number of ways to extend a given $(f_1,\dots, f_{l-i})$ to $(f_1,\dots,f_{m-l})$ and divide by the number of completions $(f_{l-i+1},\dots, f_{m-l})$ that yield the same $R$. Using Lemma~\ref{lem:extendv}, since each new vector $f_k$ is outside of $\ang{L,f_{l-i+1},\dots,f_{k-1}}+\ang{L,f_{l-i+1},\dots,f_{k-1}}$  we have
\[M_{i,l,m}=M_{i,l,2l-i}\prod_{j=0}^{m-2l+i-1}\frac{q^m-q^{2l-i+j}}{q^{m-l}-q^{l-i+j}}=M_{i,l,2l-i}\prod_{j=0}^{m-2l+i-1}\frac{q^{2l-i}(q^{m-2l+i}-q^{j})}{q^{l-i}(q^{m-2l-i}-q^{j})}=M_{i,l,2l-i}q^{l(m-2l+i)},\]
as desired.  
\end{proof}

Note that the quantity $M_{i,l,m}$ is strictly increasing in $i$ as can be seen by considering the ratio $M_{i+1,l,m}/M_{i,l,m}$. Hence it is minimized when $i=0$, which is when $L$ and $L_0$ are skew to one another.
\begin{lemma}\label{lem:AIII wt bidec}
    Suppose $\omega_0\ox\tau_0\in \Delta_{m-l,l}$. Then $c_{\omega_0\ox \tau_0}\in Z(l,m)$ has weight satisfying
    \[\nm{c_{\omega_0\ox\tau_0}}\geq 
    q^{l(m-l)}\cdot q^{l(m-2l)}\ang{l}_q=q^{l(m-l)}M_{0,l,m}=q^{l(2m-3l)}\ang{l}_q,
    \]
    with equality only when $V_{\tau_0}\sus V_{\omega_0}$.
\end{lemma}
\begin{proof}
    Since $\omega_0\ox \tau_0$ is bidecomposable, it suffices to count the number of pairs $(L,R)\in G/K$ such that $L$ is skew to $V_{\omega_0}$ and $R$ is skew to $V_{\tau_0}$. That is,
    \begin{align*}
        \nm{c_{\omega_0 \ox \tau_0}}&=\# \set{(L,R)\in G/K \mid \omega_0\wedge f_L \neq 0 \text{ and } \tau_0 \wedge f_R \neq 0} \\
        &=\sum_{\substack{L\\ \omega_0\wedge f_L\neq 0}}
       \# \set{R \in G(m-l,m) \mid f_L \wedge f_R \neq 0 \text{ and } \tau_0 \wedge f_R \neq 0 }.
    \end{align*}
Letting $\mc{L}_i(\tau_0)=\set{L\in G(l,m)\mid \dim(L\cap V_{\tau_0})=i}$, we can further decompose the expression above as
\begin{align*}
      \nm{c_{\omega_0 \ox \tau_0}}  &=\sum_{i=0}^l\sum_{\substack{L\in \mc{L}_i(\tau_0)\\ \omega_0\wedge f_L\neq 0}} \#\set{R \in G(m-l,m) \mid f_L \wedge f_R \neq 0 \text{ and } \tau_0 \wedge f_R \neq 0 }\\
      &=\sum_{i=0}^l\sum_{\substack{L\in \mc{L}_i(\tau_0)\\ \omega_0\wedge f_L\neq 0}} M_{i,l,m}
      \geq \sum_{i=0}^l\sum_{\substack{L\in \mc{L}_i(\tau_0)\\ \omega_0\wedge f_L\neq 0}} M_{0,l,m}   = q^{l(m-l)}M_{0,l,m}
\end{align*}
where the second equality is from Lemma~\ref{lem:Milm}, the inequality follows since $M_{i,l,m}$ is (strictly) increasing in $i$, and the final equality recognizes the number of terms of the summation as simply the number of points of $G(l,m)$ skew to the $(m-l)$-plane $V_{\omega_0}$. Finally, note that if $V_{\tau_0}\sus V_{\omega_0}$, then $\omega_0\wedge f_L\neq 0$ forces $L\in \mc{L}_0(\tau_0)$ always. Thus in this case, no terms $M_{i,l,m}$ for $i>0$ appear in the summation, and the inequality becomes equality.
\end{proof}
\begin{remark}
    A more detailed analysis of the arguments of the previous lemma should make it possible to describe the precise weight of any codeword that arises from a bidecomposable $(m-l,l)$-form.
\end{remark}

\begin{lemma}\label{lem:AIII wt st}
    Let $\omega \ox \tau \in \Delta_{s,t}$ with $s<m-l$ or $t<l$. Then $\nm{c_{\omega \ox \tau}}>q^{l(m-l)}M_{0,l,m}$.
\end{lemma}
\begin{proof}
    As in the previous lemma, we can write
      \begin{align*}
        \nm{c_{\omega \ox \tau}}&=\# \set{(L,R)\in G/K \mid \omega\wedge f_L \neq 0 \text{ and } \tau \wedge f_R \neq 0} \\
        &=\sum_{\substack{L\\ \omega\wedge f_L\neq 0}}
        \#\set{R \in G(m-l,m) \mid f_L \wedge f_R \neq 0 \text{ and } \tau \wedge f_R \neq 0 }
        \\
        &=\sum_{i=0}^l\sum_{\substack{L\in \mc{L}_i(\tau)\\ \omega\wedge f_L\neq 0}} \#\set{R \in G(m-l,m) \mid f_L \wedge f_R \neq 0 \text{ and } \tau \wedge f_R \neq 0 }
    \end{align*}
Suppose first that $t<l$. For each given $L$, we can let $\tau_0$ be a decomposable $l$-form such that 
\begin{equation}\label{eq:tau_0}
    V_\tau\sus V_{\tau_0} \qquad \text{ and } \qquad \dim (V_{\tau_0}\cap L)=i=\dim( V_{\tau} \cap L)
\end{equation}(such a form can be constructed by extending a basis for $V_\tau$ to $V_{\tau_0}$, adding vectors which are linearly independent from those of $L$). Then every $R$ satisfying $\tau_0 \wedge f_R\neq 0$ automatically satisfies $\tau\wedge f_R\neq0$, implying 
\[\nm{c_{\omega \ox \tau}}\geq \sum_{i=0}^l\sum_{\substack{L\in \mc{L}_i(\tau)\\ \omega\wedge f_L\neq 0}} M_{i,l,m}=\sum_{\substack{L\\ \omega\wedge f_L\neq 0}}M_{i,l,m}.\]

Next we consider two subcases.

\textbf{Case 1.} If $V_{\tau}\not\sus V_\omega$, then there will be some $L\in \mc{L}_i(\tau)$ for some $i>0$ and we will have
\[\nm{c_{\omega \ox \tau}}>\sum_{\substack{L\\ \omega\wedge f_L\neq 0}} M_{0,l,m}\geq q^{l(m-l)}M_{0,l,m}\]
where the first inequality follows from the fact that $M_{i,l,m}$ is strictly increasing in $i$, and the second follows from that fact that 
\[\#\set{ L \mid \omega \wedge f_L\neq 0}\geq q^{l(m-l)},\]
with the lower bound reached only when $\omega$ is decomposable.

\textbf{Case 2.} If $V_{\tau} \sus V_\omega$, then we still obtain 
\[\nm{c_{\omega \ox \tau}}\geq\sum_{\substack{L\\ \omega\wedge f_L\neq 0}} M_{0,l,m}\]
by considering all the $R$ such that $\tau_0\wedge f_R$, with $\tau_0$ as in \eqref{eq:tau_0} above for each given $L$. To get strict inequality it suffices to produce, for any fixed $L$, an $R$ such that $f_R\wedge\tau\neq 0$ but $f_R\wedge \tau_0=0$.  Such an $R$ can be obtained by first choosing any vector $f_1\in V_{\tau_0}\setminus V_{\tau}$. Since $\dim(V_{\tau_0}\cap L)=\dim(V_{\tau}\cap L)$ it follows that $f_1$ is also not contained in $L$.  Completing $f_1$ to any set of $(m-l)$ linearly independent vectors such that $\tau\wedge f_1\wedge \dots \wedge f_{m-l}\neq0$ and $f_L\wedge f_1\wedge \dots \wedge f_{m-l} \neq 0$ gives us the desired $R=\spn\set{f_1,\dots,f_{m-l}}$.

On the other hand, if $s<m-l$ we obtain
\[\nm{c_{\omega \ox \tau}}\geq\sum_{\substack{L\\ \omega\wedge f_L\neq 0}} M_{0,l,m}>q^{\delta}M_{0,l,m}, 
\]
where the first inequality follows from the arguments above. The second, strict inequality now follows from Proposition~\ref{prop:grassmann weights}, since in this case there are more choices of $L$ satisfying $\omega\wedge f_L\neq 0$ when $\omega$ is not decomposable.
\end{proof}

\begin{theorem}\label{thm:min-dist}
    The code $Z(l,m)$ has minimum distance 
    \[d=q^\delta M_{0,l,m}=q^
    \delta (q^{l(m-2l)}\ang{l}_q)=(q^{\delta})^2\frac{\ang{l}_q}{q^{l^2}}
    \]
    where $\delta=l(m-l)$.
\end{theorem}
\begin{proof}
    This is a direct consequence of Lemmas~\ref{lem:AIII wt bidec} and~\ref{lem:AIII wt st} and the decomposition of $U^*$ stated in \eqref{eq: bidecomp}.
\end{proof}
\begin{proposition}
    The number of minimum distance codewords of $Z(l,m)$ is $(q-1)\qbinom{m}{l}\qbinom{m-l}{l}$. These are $c_{\omega_0\ox \tau_0}$ such that $\omega_0\ox\tau_0$ is bidecomposable and $V_{\tau_0}\sus V_{\omega_0}$.
\end{proposition}
\begin{proof}
    Lemma~\ref{lem:AIII wt st} shows that codewords of non-bidecomposable forms have weight strictly greater than those of bidecomposable forms. Further, Lemma~\ref{lem:AIII wt bidec} shows that $V_{\tau_0}\sus V_{\omega_0}$ is necessary to obtain minimal weight among bidecomposable forms. Thus, a minimum weight codeword can be constructed as a choice of:
    \begin{itemize}
        \item an $(m-l)$-dimensional subspace $V_{\omega_0}$ of $V$, for which there are $\qbinom{m}{l}$ possibilities,
        \item an $l$-dimensional subspace $V_{\tau_0}$ of $V_{\omega_0}$, for which there are $\qbinom{m-l}{l}$ possibilities, and
        \item a non-zero scalar to account for distinct representatives $\omega_0\ox \tau_0\in U^*$ of the same pair of subspaces, for which there are $(q-1)$ possibilities.
    \end{itemize}
    Multiplying gives the result.
\end{proof}

\section{Discussion and conclusion} \label{sec:disc}

Here we compare the parameters of $Z(l,m)$ and other codes related to Grassmann codes. Often, one considers the relative parameters of \defn{rate} $R=k/n$ and \defn{relative minimum distance} $D=d/n$ when discussing asymptotic behavior of codes. Recall that these parameters always satisfy $0\leq R, D \leq 1$. As per \cite[p. 2]{TVN1}, ``good" codes have rates and relative minimum distance as large as possible. We will start with these parameters for type AIII codes.

From Lemma~\ref{lem:nk-AIII-code}, the type $AIII$ code $Z(l,m)$ has rate given by 
\begin{equation}\label{eq:R}
    R=\frac{\binom{m}{l}^2}{q^\delta\qbinom{m}{l}}\geq \frac{\binom{m}{l}^2}{\qbinom{m}{l}^2}.
\end{equation}
As the type AIII code $Z(l,m)$ is closely related to the double Grassmann code $C(l,m;m-l,m)$, it is most natural to compare these two codes. Notice that the right-hand expression in \eqref{eq:R} gives the rate for $C(l,m;m-l,m)$, indicating an advantage of $Z(l,m)$ over the double Grassmann code. This also allows us to obtain the following.

\begin{proposition}
    The rate $R$ of the code $Z(l,m)$ satisfies the following.
    \begin{itemize}
        \item As $q\to 1$, $R\to 1$.
        \item As $q\to \infty$, $R\to 0$.
    \end{itemize}
\end{proposition}
\begin{proof}
    The first statement follows from the fact that 
    $\frac{\binom{m}{l}^2}{\qbinom{m}{l}^2}\leq R\leq 1,$
and that $\qbinom{m}{l}\to \binom{m}{l}$ as $q\to 1$. The second statement is immediate from \eqref{eq:R}.
\end{proof}
This behavior is also true of Grassmann codes and, more generally, Schubert codes, as can be observed from the formulas in \cite{ghorpadeTsfasman2005}. Notice, furthermore, that since $\qbinom{m}{l}$ has leading term $q^\delta$, these lengths of $Z(l,m)$ and $C(l,m;m-l,m)$ approach equality as $q$ tends to infinity.

Next we consider the relative minimum distance $D=d/n$ of $Z(l,m)$. In general, tradeoffs between rate and relative minimum distance are to be expected. Indeed, the ratio of the (relative) minimum distance of these codes is $\ang{l}_q/q^{l^2}$ which can be viewed as the proportion of invertible $l \x l$ matrices inside the set of all $l \x l$ matrices. Our last result illustrates the limiting behavior of this parameter in $q$.

\begin{proposition}
     The relative minimum distance $D$ of the code $Z(l,m)$ satisfies the following.
    \begin{itemize}
        \item As $q\to 1$, $D\to 0$.
        \item As $q\to \infty$, $D\to 1$.
    \end{itemize}
\end{proposition}
\begin{proof}
From Lemma~\ref{lem:nk-AIII-code} and Theorem~\ref{thm:min-dist}, we know that 
\begin{equation}
\label{eq:D}
    D=\frac{q^\delta M_{0,l,m}}{q^\delta\qbinom{m}{l}}=\frac{q^{l(m-2l)}\ang{l}_q}{\qbinom{m}{l}}.
\end{equation}
Since $\lim_{q\to 1}\qbinom{m}{l}\neq 0$, the first claim follows by directly substituting $q=1$ since then $\ang{l}_q=0$. 

For the second claim, the right-hand expression of \eqref{eq:D} gives us
\[D=\frac{q^{\delta
}+l.o.t}{q^{\delta}+l.o.t},\]
where $l.o.t$ stands for ``lower order terms," implying that $D\to 1$ as $q\to\infty$.
\end{proof}

Comparing with the double Grassmann code, $C(l,m;m-l,m)$ has
\[D=\frac{q^{2\delta}}{\qbinom{m}{l}^2}=\frac{q^{2\delta}}{q^{2\delta}+l.o.t}.\]
This implies that $D\to 1 $ as $q\to\infty$ and it approaches $\frac{1}{\ab{G(l,m)\x G(m-l,m)}}$ as $q\to 1$.  This behavior is also similar to the case of Schubert (and in particular, Grassmann) codes where the relative minimum distance goes to $1$ as $q\to \infty$. As $q\to 1$, the relative minimum distance for the code obtained from the Schubert variety $\Omega_\alpha$ indexed by a partition $\alpha$ goes to $\frac{1}{\ab{\Omega_\alpha}}$. This can be deduced from the minimum distance value conjectured in \cite{ghorpadeLachaud00} and established by Xiang in \cite{xiang08}.

\subsection*{Acknowledgements} This work was largely completed while A. Bingham was a Research Associate in residence at IIT Bombay during the Spring 2025 semester. During this time, both authors were partially supported by the grant DST/INT/RUS/RSF/P-41/2021 from the Department of Science \& Technology, Govt. of India. Currently, A. Bingham is supported by FONDECYT-ANID grant 3250472, and S. R. Ghorpade is partially supported by the Indo-Norwegian Cooperation Programme 2024 (INCP-2) from the University Grants Commission, Govt. of India.

\subsection*{Statement on AI use} We did not use any AI for proofreading, creation of diagrams, exploration, brainstorming, computation, mathematical reasoning, proving, or in any other capacity.

\end{document}